\documentclass[11pt,oneside,reqno]{amsart}
\usepackage[T1]{fontenc}
\usepackage{lmodern}
\usepackage[letterpaper,textwidth=6.17in,textheight=9.20in,centering]{geometry}
\usepackage{mathtools,amssymb,booktabs,xcolor}
\usepackage[expansion=false]{microtype}
\definecolor{ink}{HTML}{145064}
\usepackage[colorlinks=true,allcolors=ink,bookmarksnumbered=true]{hyperref}
\hypersetup{pdftitle={A first fundamental theorem for special orthogonal arcs},
 pdfauthor={Nathan Myles Nichols},
 pdfsubject={Invariant theory of vector arcs and fusion products of current algebra modules}}
\newtheorem{theorem}{Theorem}[section]
\newtheorem{lemma}[theorem]{Lemma}
\newtheorem{proposition}[theorem]{Proposition}
\newtheorem{corollary}[theorem]{Corollary}
\theoremstyle{remark}
\newtheorem{remark}[theorem]{Remark}
\newtheorem{example}[theorem]{Example}
\numberwithin{equation}{section}
\allowdisplaybreaks[1]
\newcommand{\C}{\mathbb C}

\newcommand{\SO}{\mathrm{SO}}
\newcommand{\OO}{\mathrm O}
\newcommand{\GL}{\mathrm{GL}}
\newcommand{\sln}{\mathfrak{sl}}
\newcommand{\son}{\mathfrak{so}}
\newcommand{\gln}{\mathfrak{gl}}
\newcommand{\g}{\mathfrak g}
\newcommand{\Ualg}{\mathcal U}
\newcommand{\Sym}{\operatorname{Sym}}
\newcommand{\im}{\operatorname{im}}

\newcommand{\Hilb}{\operatorname{Hilb}}
\newcommand{\ch}{\operatorname{ch}}

\newcommand{\Fus}{\mathcal F}
\newcommand{\T}{\mathbf T}
\newcommand{\W}{\mathcal W}
\newcommand{\qbin}[1]{(q)_{#1}}
\newcommand{\arc}{J_\infty}
\newcommand{\red}{\mathrm{red}}
\newcommand{\topv}{v_{\mathrm{top}}}
\newcommand{\arxiv}[1]{\href{https://arxiv.org/abs/#1}{arXiv:#1}}

\title[Special orthogonal arcs]{A first fundamental theorem\\ for special orthogonal arcs}
\author{Nathan Myles Nichols}
\thanks{\textit{Email address:} \href{mailto:nathan.n.nichols@proton.me}{\nolinkurl{nathan.n.nichols@proton.me}}}
\date{22 December 2026}

\begin{document}
\begin{abstract}
For $n\ge3$, we prove a first fundamental theorem for the action of the
special orthogonal arc group $\SO_n(\C[[t]])$ on any number of vector
arcs. The invariant ring is generated by the coefficients of
inner products and oriented volumes. For the full orthogonal arc
group, inner product coefficients alone no longer suffice in general.
We describe the additional generators and obtain a graded character
formula using fusion products of current algebra modules.
\end{abstract}

\maketitle
\section{Vector arcs and the invariant ring}
\label{sec:intro}

Let $V=\C^n$ with bilinear form $(x,y)=x^\top y$, and let $n\ge3$.
A point of $\arc(V^m)$ is a matrix of $m$ formal vector series
\[
 X(t)=[x_1(t),\ldots,x_m(t)],\qquad
 x_j(t)=\sum_{p\ge0}x_{j,p}t^p .
\]
The coordinate ring $P$ of $\arc(V^m)$ is the polynomial ring in the entries of
the $x_{j,p}$. Every polynomial depends on only finitely many of them.
Give each entry of $x_{j,p}$ polynomial degree one and Taylor weight
$p$. We let $g(t)\in\SO_n(\C[[t]])$ act by left multiplication on $X(t)$.
For $I\subseteq\{1,\ldots,m\}$ of size $n$ take the columns in increasing
order and put
\begin{equation}\label{eq:measurements}
 G_{ij,r}=[t^r]\,x_i(t)^\top x_j(t),\qquad
 \Phi_{I,r}=[t^r]\det X_I(t).
\end{equation}
We call $G_{ij,r}$ the Gram coefficients and $\Phi_{I,r}$ the volume
coefficients. Both families are invariant. For example,
the first coefficient of an inner product beyond the constant term is
$(x_{i,0},x_{j,1})+(x_{i,1},x_{j,0})$. A moving rotation can change
each summand while preserving their sum.

\begin{theorem}\label{thm:fft}
For every $m\ge0$,
\[
 P^{\SO_n(\C[[t]])}
   =\C[G_{ij,r},\Phi_{I,r}\mid r\ge0].
\]
In Taylor weight $w$ the homogeneous component is spanned by products
whose coefficient indices sum to $w$.
\end{theorem}

An invariant of degree $d$ involving only the input coefficients
$x_{j,p}$ with $p\le k$ has Taylor weights at most $dk$. Thus the
theorem allows indices as large as $dk$ in \eqref{eq:measurements}.
Bounding these indices in terms of the jet order $k$ alone is a
separate question.

\begin{corollary}\label{cor:orthogonal}
For every $m\ge0$,
\[
 P^{\OO_n(\C[[t]])}
   =\C[G_{ij,r},\Phi_{I,p}\Phi_{J,q}\mid p,q,r\ge0].
\]
\end{corollary}

\begin{proof}[Proof of Corollary \ref{cor:orthogonal} from Theorem \ref{thm:fft}]
Since $\C[[t]]$ is a domain, an orthogonal matrix over it has
determinant $1$ or $-1$. Thus each Gram coefficient is invariant,
and so is every product of two volume coefficients. It remains to
express an arbitrary orthogonal invariant $f$ in these generators.

By Theorem~\ref{thm:fft} we can write $f=F(G,\Phi)$ for a polynomial
$F$. A constant reflection fixes $f$ and all the $G_{ij,r}$ and
negates each $\Phi_{I,r}$. Hence
\[
 f=\tfrac12\bigl(F(G,\Phi)+F(G,-\Phi)\bigr).
\]
The average retains just the monomials with an even number of volume
factors. Pairing those factors gives the required expression.
\end{proof}

For ordinary vectors, a product of two volumes is a Gram minor.
For arcs this identity expresses the sum
$\sum_{p+q=r}\Phi_{I,p}\Phi_{J,q}$ in the Gram coefficients.
Can we also express each summand in this way?

Take $m=2n$ and write $X_r=[t^r]X(t)$. We exhibit an invariant
outside the algebra generated by the Gram coefficients.
The determinant of the matrix obtained by stacking $X_0$ above $X_1$
is invariant under all orthogonal arcs. Indeed the two block rows
transform by a block triangular matrix with determinant
$\det(g(0))^2$. This nonzero multilinear polynomial alternates in all
$2n$ labels. If it were a polynomial in the
Gram coefficients, we could take the component of multidegree
$(1,\ldots,1)$ in the labels. Each product in that component is
symmetric in some pair of labels, so its total alternation is zero.

To see where the volume products enter, write the same determinant as
\[
 [s^0t^n]\det\begin{pmatrix}X(s)\\ X(t)\end{pmatrix}.
\]
Indeed, set $s=0$ and subtract the first block row from the second.
The lowest possible power of $t$ in the determinant is then $t^n$.
Expansion along the first $n$ rows of the original two-variable
matrix gives a signed sum of $\Phi_{I,0}\Phi_{I^c,n}$. At least one
of these products therefore lies outside the Gram algebra.

\subsection*{Background and scope}
At weight zero the theorem is the classical first fundamental theorem
for the special orthogonal group, for which see, for instance,
\cite[Theorem 2.1 and Remark 2.2]{LZ}. Linshaw, Schwarz and Song
proved the isomorphism of the jet quotient rings in the case $m=n$
at all orders, including arcs \cite[Theorem 4.7]{LSS}. This implies
generation on fewer inputs by specialization. Linshaw and Song
established arc analogues of the fundamental theorems for general
linear, symplectic and special linear groups using standard monomials
\cite{LS1,LS2,LS3}.

For the quotient $Y=V^m/\!/\SO_n$, Theorem~\ref{thm:fft} says that
pullback from $\C[\arc Y]$ onto the invariant ring is surjective.
Its kernel is precisely the nilradical (Corollary~\ref{cor:reduced}).

\subsection*{Proof method}
Fix a polynomial degree and a Taylor weight. By duality, products of
the coefficients in \eqref{eq:measurements} span the invariants in
this bidegree if and only if they detect every nonzero class in the
corresponding space of coinvariants (Lemma~\ref{lem:dual}).

We filter the coinvariants by spatial row counts. Following the
viewpoint of current Howe duality \cite{FKM}, we use the commuting
action of the current algebra on the vector labels. It preserves
the filtration because changing labels leaves row counts unchanged.
For each layer we choose products of Gram minors and volumes that
match its row counts. Each factor has its own formal variable,
which we call its time.

The difficulty is to show that these tests detect the whole layer.
At distinct times one can act on the factors independently by
interpolation. Passing to distinct times too early, however, can
lose information. For example, in a module over $\C[u,v]$, a
nonzero class killed by $u-v$ disappears upon inverting $u-v$.

We therefore bound the dimension of the entire layer before
specializing any times. A calculation on two rows and two labels
gives, after a second filtration, the relations in Naoi's presentation
of a fusion product \cite[Theorem 3.3]{Naoi}. Each graded piece of
this filtration is therefore a quotient of a direct sum of copies
of the fusion product. Counting these copies by means of symmetric
polynomials in the times gives an upper bound in each weight.

We then use a single choice of distinct times to prove that the
image of the tests contains enough independent polynomial vectors
to attain the bound. The tests thus detect every nonzero class on
the first layer in which it appears. The same count gives the
graded character.

\section{The spatial filtration}
\label{sec:filtration}

Fix the polynomial degree $d>0$. For the proof we may enlarge the
number of labels so that
\begin{equation}\label{eq:stable}
 m\ge n+d .
\end{equation}
An invariant on the original inputs extends by ignoring the added
ones. Setting these inputs to zero in an expression for the extension
then proves generation at the original $m$.

Let $U=\C^m$ with basis $u_1,\ldots,u_m$. We call a column label
$j$ a \emph{color} to distinguish it from a spatial row $a$. A
\emph{letter} $[a,j,p]$ is the input with $t^p e_a$ in column $j$
and zero in every other column, where $e_a$ is the $a$th standard
basis vector of $V$. Its mode is $p$. Thus we put
\[
 [a,j,p]=e_a\otimes u_j\otimes t^p,\qquad
 T=\Sym^d(V\otimes U\otimes\C[t]),\qquad
 Q=T/\son_n[t]T.
\]
Here $\son_n[t]T$ denotes the linear span of the images. On a product
of letters, $Xt^s$ acts by summing over replacements of a letter by
its transform under $X$, raising the mode $p$ of that letter by $s$.
The spatial currents act on $V$. Color currents in $\gln_m[t]$
act on $U$, commute with the spatial action and descend to $Q$.
Write $E_{ij}[s]=E_{ij}\otimes t^s$ for a color matrix unit at mode
$s$. Thus $E_{ij}[s]$ changes color $j$ to color $i$.

\begin{lemma}\label{lem:dual}
The weight-$w$ piece of $Q$ is finite dimensional and its dual is
the space of rotation arc invariants of degree $d$ and weight $w$.
\end{lemma}
\begin{proof}
Pair a polynomial $f$ with a product $y_1\cdots y_d$ of input letters by
\begin{equation}\label{eq:polar}
 \frac{1}{d!}\,[s_1\cdots s_d]\,f\Big(\sum_{i=1}^d s_i y_i\Big).
\end{equation}
This identifies the space of all polynomials of the given bidegree
with the dual of $T[w]$, where $[w]$ denotes the Taylor grading.
Only modes through $w$ occur. The vanishing of the pairing on the
spatial current images is precisely infinitesimal invariance for
$\SO_n(\C[t]/(t^{w+1}))$. This group is connected and its elements lift
to arcs. Indeed the constant group is connected, and in the kernel
of evaluation at zero one can remove each successive coefficient
by a factor $\exp(t^s X)$, $s\ge1$, with $X$ skew-symmetric.
Orthogonality forces the first unremoved coefficient to be skew.
This also parametrizes the kernel by products of connected spaces.
Thus the infinitesimal equations suffice, and every rotation arc gives
such a truncated action.
\end{proof}

In particular we may work in individual weights. The decomposition
of invariants into weights also follows from the homogeneity of each
infinitesimal equation. When we polarize a product of series, we give each factor its
own formal variable, called its \emph{time}. For example, the
coefficient of $u^p v^q$ in $\det X_I(u)\det X_J(v)$ is
$\Phi_{I,p}\Phi_{J,q}$. We refer to the letters assigned to one
factor as a block.
By \eqref{eq:polar}, every assignment of letters to factors then
contributes the corresponding product of time powers, with the
multilinear spatial and color factors. A mode increase by $s$ at a
letter assigned time $u$ contributes the multiplier $u^s$.

\subsection*{The layers}
Sort the spatial row counts of a monomial of $T$ into a partition
$\lambda=(\lambda_1,\ldots,\lambda_n)$ in decreasing order, with zero
parts allowed. Use decreasing lexicographic order on the partitions.
Let $Q_{\ge\lambda}$ and $Q_{>\lambda}$ be the images in $Q$ of
the spans for counts at least $\lambda$ and strictly larger than
$\lambda$, respectively. These are color submodules since recoloring
does not change any row count. Write
\[
 Q_\lambda=Q_{\ge\lambda}/Q_{>\lambda}.
\]
Constant rotations act trivially in $Q$. Permutations of spatial
directions, corrected by one sign if necessary to have determinant
one, permit us to use exactly $\lambda_a$ letters on row $a$.
A simultaneous sign change in any two directions forces
$\lambda_a\equiv\lambda_b\pmod 2$ for all $a,b$ if the layer is nonzero.

To test this layer we use two kinds of blocks. A Gram minor of
size $i<n$ has height $i$. By Cauchy--Binet it is a sum of products
of two minors of $X$ on the same $i$ rows, so each summand uses two
letters per selected row. A volume has height $n$ and uses one
letter on every row.

Let $c_i$ count the blocks of height $i$ and $\ell_i$ the letters
per selected row in each such block. To obtain the profile $\lambda$
when every block of height $i$ uses the first $i$ rows, we need
\begin{equation}\label{eq:factors}
 \begin{aligned}
  c_i&=(\lambda_i-\lambda_{i+1})/2,& \ell_i&=2 &&(i<n),\\
  c_n&=\lambda_n,&\ell_n&=1 .
 \end{aligned}
 \qquad
 \lambda_a=\sum_{i\ge a}\ell_i c_i.
\end{equation}
Unless otherwise specified the block heights run from $1$ to $n$.
We pad $\lambda$ by zeros when viewing it as a weight of $\gln_m$.

\begin{lemma}\label{lem:cyclic}
Each layer is cyclic under $\gln_m[t]$ with generator
\[
 v=\prod_{a=1}^n [a,a,0]^{\lambda_a}.
\]
\end{lemma}
\begin{proof}
Fix a target monomial with the ordered row counts. By
\eqref{eq:stable} there are $n$ distinct colors unused by the target.
Send the original $n$ colors of $v$ to these by a constant color
permutation. Indeed, in each Taylor weight the cyclic span is a
$\gln_m$-stable subspace of a finite-dimensional $\GL_m$-module.
It is therefore stable under the connected group $\GL_m$.
Now, for each desired letter, apply the matrix unit from its row's
unused color to the desired color in the desired mode. No resulting
letter is used as a source. The product gives the target times
$\prod_a\lambda_a!$.
\end{proof}

\subsection*{Diagonal representatives}
Diagonal currents change the modes of the letters of $v$ without
changing their colors. To keep track of these shifts in the
relations of Section~\ref{sec:relations}, we encode the modes
by polynomials. For each row $a$ let $Z_a$ be a list
of $\lambda_a$ formal variables. A monomial on these lists specifies
the modes of the letters of $v$ by its exponents. Mapping it to the corresponding product
of letters is unchanged by permutations within each list. Thus we
may average over these permutations and write $v_H$ for the image in
$Q_\lambda$ of a separately symmetric polynomial $H$. We have $v_1=v$.
For $p_s(Z)=\sum_{z\in Z}z^s$,
\begin{equation}\label{eq:power}
 E_{aa}[s]v_H=v_{p_s(Z_a)H}\qquad(1\le a\le n,\ s>0).
\end{equation}
We have only assigned vectors to polynomials. We do not presume that
the polynomial ring on the separate lists acts on $Q_\lambda$.

\section{Two rows on two colors}
\label{sec:plane}

We need relations between words on two adjacent rows of a fixed
layer. A functional on the layer vanishes on words with a strictly larger
sorted row profile. On the two rows this forces the components
of low second-row degree to vanish. We first determine the lowest
component that can contribute, then apply the result to the layer.

Consider a plane with two vector arcs written as the columns of
$\left(\begin{smallmatrix}x_1&x_2\\y_1&y_2\end{smallmatrix}\right)$.
Use $y$-degree to mean the number of letters from the second row,
counting all modes. Put
\[
 g_{ij}=x_i x_j+y_i y_j,\qquad D=x_1y_2-x_2y_1,\qquad q_{ij}=x_i x_j.
\]
These are series, with products taken at a common time.

\begin{lemma}\label{lem:plane}
Let $a\ge b\ge0$ with $a-b=2c$. Suppose a polynomial invariant of
$\SO_2(\C[[t]])$ of degree $a+b$ has zero components in $y$-degrees
less than $b$. Its component of $y$-degree $b$ is a linear combination
of products of $b$ coefficients of $D$ and $c$ coefficients of the
$q_{ij}$. Each factor can have its own coefficient index.
\end{lemma}

\begin{proof}
The least number of area factors in an expression for the
invariant can be smaller than $b$, because terms of lowest
$y$-degree may cancel. We will show that each such cancellation
allows us to replace a Gram determinant by $D^2$, increasing the
number of area factors by two.

First we recall why the coefficients of $g_{ij}$ and $D$ generate
in the plane (see also \cite[Theorem 4.7]{LSS}). Polarize the inputs
and choose two isotropic basis vectors so that the spatial group is the
torus with weights $1,-1$. On ordered letters the constant torus requires
the same number $l$ of each sign. Encode the modes as exponents in two
lists of variables $\alpha_1,\ldots,\alpha_l$ and $\beta_1,\ldots,\beta_l$.
For this fixed assignment of signs the current quotient is
\[
 \C[\alpha,\beta]/(p_s(\alpha)-p_s(\beta)\mid s>0).
\]
Indeed each positive current acts by multiplication by the displayed
difference, up to a common nonzero scalar. Newton's identities equate
the two monic polynomials with roots the two lists. The quotient is
free over $\C[\alpha]$. Adjoin $\beta_1$ as a root of the first monic
polynomial, divide by the monic linear factor obtained, and adjoin
$\beta_2$ as a root of the quotient. Continuing gives exactly the
equality of factorizations by uniqueness of monic division. Over the
fraction field of $\C[\alpha]$ the roots are distinct, so evaluation
on all permutations of the $\alpha$'s is injective. Freeness gives
injectivity before passage to the field. Under such a permutation a positive and a negative
slot share each variable. Modes $p,q$ in those two slots contribute
the power $\alpha_j^{p+q}$ of their common variable $\alpha_j$.
Extracting its coefficient of order $k$ thus sums over $p+q=k$,
as in the coefficient of a pairing at a common time. Dualizing
the injection in each Taylor weight shows that products of these
pairing coefficients span the invariants on ordered inputs. Each
ordered pairing is a linear combination of the metric and area.
Specializing the polarized letters proves the generation assertion.

To identify the cancellations, replace each Gram series by its
$y$-degree zero term and keep the area series. We therefore need
the kernel of the substitution
\begin{equation}\label{eq:rankonesub}
 (A,B,C,H)\ \longmapsto\ (x_1^2,x_1x_2,x_2^2,D)
\end{equation}
on coefficients through any order $N$, with four independent series on
the left. It is generated by the coefficients through $N$ of $AC-B^2$.
Here are the scheme-theoretic details. In the variables of $A,B,C$
the $N+1$ equations define an integral complete intersection. Where
the constant triple is nonzero, either $A_0$ or $C_0$ is a unit.
Solving for the opposite series gives two smooth irreducible charts
of dimension $2(N+1)$ which meet in a dense open set of both.
Over the zero constant triple the dimension is zero for $N=0$ and
three for $N=1$. For $N\ge2$ it is $2(N-1)+3$ by induction, since
factoring $t$ out of each series leaves the equations through $N-2$
and three free top coefficients. These dimensions are all strictly
less than $2(N+1)$. By the height bound every component has dimension
at least $2(N+1)$, so the open charts give a dense irreducible union.
The ideal has the expected height, hence is a complete intersection
in the polynomial ring and has no embedded primes. It is generically
reduced, proving the claim of integrality.
On $A_0\ne0$ the choice $x_1=\sqrt A$, $x_2=B/x_1$ realizes the triple.
We are free to set $y_1=0$, $y_2=H/x_1$. This proves the kernel assertion
including the arbitrary coefficients of $H$.

Express the invariant in the coefficients of $g,D$ in a fixed degree
and Taylor weight. Suppose the smallest number $j$ of area factors
is less than $b$. The sum of the terms with $j$ areas is zero on replacing
$g$ by $q$, since this substitution gives exactly the component in
$y$-degree $j$. By \eqref{eq:rankonesub} that sum, as a formal polynomial
in the coefficients of $g,D$, belongs to the ideal generated by the
coefficients of $g_{11}g_{22}-g_{12}^2$. Take multipliers homogeneous
of area degree $j$, since those generators contain no area variables.
Replacing the determinant series by $D^2$ increases the number of
area factors in these terms by two. Repetition removes all terms with
fewer than $b$ areas. Taking the $y$-degree $b$ component of the result
gives the lemma.
\end{proof}

\subsection*{Restriction of a functional on a layer}
Fix adjacent rows $i,i+1$, with $i<n$, and write
$a=\lambda_i$, $b=\lambda_{i+1}$. Hold all letters of the other rows
fixed as spectators. Use only colors $i,i+1$ on these two rows.
Pull a functional on $Q_\lambda[w]$ back to $Q_{\ge\lambda}[w]$,
extend it linearly to $Q[w]$, and set it equal to zero in all
other weights. It still vanishes on $Q_{>\lambda}$. Fixing the
spectators gives a functional on symmetric products of $a+b$
plane letters. If the spectators have total mode $e$, the
functional has weight $w-e$ and is zero for $e>w$. By
\eqref{eq:polar} it corresponds to a polynomial on the two plane
inputs. A plane current kills every spectator, so its action on the
remaining letters gives a spatial current image in $T$. The
polynomial is therefore invariant.

If the second row has fewer than $b$ letters, the first has more than
$a$. Transferring a positive number from the smaller of two counts to
the larger strictly increases the sorted list lexicographically, also
when there were ties. Thus the restricted polynomial satisfies the
vanishing hypothesis of Lemma \ref{lem:plane}. To prove an identity on
these inputs in $Q_\lambda$, it therefore suffices to test all products
of $b$ area coefficients and $c_i$ first-row pair coefficients.
All subsequent uses of this restriction allow arbitrary fixed spectator
modes. We require no action of a current on a subset of the letters
after passage to coinvariants.

\section{Relations on the diagonal representatives}
\label{sec:relations}

In the plane tests, an area uses one letter from each row at the
same time, and a first-row pair uses two letters at one time.
We use this observation to determine which mode assignments give
the same diagonal representative.

Let $T_i=(T_{i,1},\ldots,T_{i,c_i})$ be independent lists, write
$\T$ for their union, and set
\begin{equation}\label{eq:ringR}
 R=\bigotimes_{i=1}^n \C[T_i]^{S_{c_i}}\ \subseteq\ \C[\T].
\end{equation}
Each parameter has weight one. Write $lZ$ for the multiset in which
every entry of $Z$ occurs $l$ times. Consider the substitution $\rho$
on separately symmetric row polynomials defined by
\begin{equation}\label{eq:lists}
 Z_a=\bigsqcup_{i\ge a}\ell_i T_i .
\end{equation}

\begin{lemma}\label{lem:diagonal}
The substitution $\rho$ is onto $R$ and $v_H$ depends only on
$h=\rho(H)$. Denote that vector by $v(h)$.
\end{lemma}
\begin{proof}
Consider the substitution on a single adjacent pair of rows,
leaving all the other lists free,
\begin{equation}\label{eq:adjacent}
 Z_i= Z_{i+1}\sqcup 2T_i,\qquad i<n .
\end{equation}
Use the plane tests of Section~\ref{sec:plane} with independent
times for the factors. Locally we number rows $i,i+1$ and colors
$i,i+1$ as $1,2$. A diagonal word therefore has only the letters
$[i,i,p]$ and $[i+1,i+1,p]$ in the plane, corresponding to
$x_1$ and $y_2$. Each nonzero
assignment fills an area with $x_1,y_2$ and a first-row pair with two
$x_1$'s. Thus the second row receives the area times, and the first row
receives these once and the pair times twice. Every assignment reads
the row polynomial at \eqref{eq:adjacent}. In particular the kernel
of this substitution, including its arbitrary polynomial multiples
in the separately symmetric ring, gives zero in the layer. For a
polynomial involving spectator variables one can expand in those
variables before the test.

Let $J$ be the sum of these adjacent kernels. We have proved
that $v_H=0$ for $H\in J$. Two lifts of the same $h$ differ by
an element of $\ker\rho$, so it suffices to prove that
$\ker\rho=J$. The inclusion $J\subseteq\ker\rho$ follows from
\eqref{eq:lists}.
The power sums of $T_i$ have the following lifts $\widetilde p_{i,s}$ under $\rho$.
\begin{equation}\label{eq:powerlift}
 \widetilde p_{i,s}=
 \begin{cases}
 (p_s(Z_i)-p_s(Z_{i+1}))/2,& i<n,\\
 p_s(Z_n),&i=n
 \end{cases}
 \qquad(s\ge1).
\end{equation}
This proves surjectivity. To see $\ker\rho=J$, define a map from $R$
to the row ring modulo $J$ by expressing the first $c_i$ elementary
symmetric functions of each $T_i$ via \eqref{eq:powerlift} and Newton's
identities. These elementary functions freely generate $R$.
For $s>c_i$ the value $\widetilde p_{i,s}$ is forced modulo the single
kernel of \eqref{eq:adjacent}, since the identity with the polynomial
in the elementary functions holds after that substitution. This
includes $c_i=0$, and at $i=n$ it is automatic. Telescoping
\eqref{eq:powerlift} now recovers all the row power sums. The map so
defined is inverse to the map induced by $\rho$. This proves the
assertion as an equality of ideals.
\end{proof}

We next derive relations for the color currents on these vectors.
We will clear the denominators in a power of a lowering current by
a monic polynomial. In Section~\ref{sec:fusion} the terms below its
leading term will disappear on passing to a filtration quotient.

For $1\le i<m$ put
\[
 e_i[s]=E_{i,i+1}[s],\quad f_i[s]=E_{i+1,i}[s],\quad
 h_i[s]=E_{ii}[s]-E_{i+1,i+1}[s],\quad
 F_i(z)=\sum_{s\ge0}f_i[s]z^{-s-1}.
\]
Use empty lists with $c_i=0$, $\ell_i=1$ for $n<i<m$. The variable
$z$ in this series is independent of all times. For $r\ge1$ define
\begin{equation}\label{eq:monic}
 L_i(r)=c_i\min(r,\ell_i),\qquad
 \prod_{\alpha=1}^{c_i}(z-T_{i,\alpha})^{\min(r,\ell_i)}
     =\sum_{j=0}^{L_i(r)} A_{i,r,j}\,z^{L_i(r)-j}.
\end{equation}
In particular $A_{i,r,0}=1$, and $A_{i,r,j}$ is homogeneous of weight $j$.

Here and below the constant color weight refers to the diagonal
matrices in the mode-zero copy of $\gln_m$.

\begin{proposition}\label{prop:currents}
For $h\in R$ the vector $v(h)$ has constant color weight $\lambda$ and
satisfies
\begin{align}
 e_i[s]v(h)&=0 &&(s\ge0),\label{eq:raising}\\
 h_i[s]v(h)&=v\big(\ell_i p_s(T_i)h\big) &&(s>0).\label{eq:cartan}
\end{align}
For every $i,r$ the series
\begin{equation}\label{eq:clearing}
 \sum_{j=0}^{L_i(r)} z^{L_i(r)-j} F_i(z)^r\,v(A_{i,r,j}h)
\end{equation}
has no strictly negative powers of $z$ in $Q_\lambda$.
\end{proposition}

\begin{proof}
The color weight follows from the diagonal words. Equation
\eqref{eq:cartan} follows from \eqref{eq:power} and
\eqref{eq:powerlift}. For $i<n$ let $b=\lambda_{i+1}$. If $b>0$ a
raising changes one letter of color $i+1$ to $i$. Every area in a plane
test needs a letter of each color, and fewer than $b$ letters of color
$i+1$ remain. If $b=0$ or $i\ge n$, the source color is absent.
This proves \eqref{eq:raising}.

Fix $i<n$ and a homogeneous lift $H$ of $h$, working by linearity in
the weight. Lift the coefficients $A_{i,r,j}$ by \eqref{eq:powerlift}
on the two rows, and use the products of these lifts with $H$ as the
representatives in \eqref{eq:clearing}. Each application of $F_i(z)$
changes a first-row letter from color $i$ to color $i+1$. The only
possible contributions to the $r$-th power come from ordered choices
of $r$ distinct first-row letters. Every second-row letter still has
color $i+1$. A changed letter consequently cannot be in an area on
a nonzero assignment. The $c_i$ first-row pairs must receive all the
changes.

For a chosen assignment, a letter changed in a pair at time $u$
contributes, in addition to its previous time power,
\[
 \sum_{s\ge0} u^s z^{-s-1}=\frac{1}{z-u},
\]
expanded at infinity. The list of times on the two spatial rows is
still \eqref{eq:adjacent}. Therefore the lifts of the $A_{i,r,j}$,
summed with their indicated powers of $z$, give precisely the monic
polynomial in \eqref{eq:monic} at these pair times. At most
$\min(r,2)$ changes occur in each pair. The polynomial clears every
denominator, separately for each assignment. To see that the multipliers
are read with no correction, keep the letters ordered during polarization.
For any fixed choices of changed letters and assignment, summing their
original mode powers with the coefficients of a row polynomial evaluates
that polynomial on the assigned lists. The geometric series above
account only for the additional modes. Symmetry within each row makes
the evaluation independent of the ordering.

To apply the plane tests in a single Taylor weight, set
$L=L_i(r)$ and fix an exponent $p$ of $z$ in \eqref{eq:clearing}.
In the $j$th summand the $r$ current modes must sum to
$L-j-r-p$, since each contributes an additional $-1$ to the
exponent. The multiplier has weight $j$, so every contribution
has Taylor weight $\deg h+L-r-p$. The tests thus prove the
vanishing of each coefficient with $p<0$ in the layer.

For $i=n$ take an ordered tensor lift of the row-$n$ letters before
symmetrizing. Each can be changed at most once and contributes the
factor $(z-u)^{-1}$ for its own variable $u$ in $Z_n=T_n$.
The corresponding product of the linear factors clears the
denominators already on representatives. For $i>n$ there are no
letters to change.
\end{proof}

The position of the coefficient $A_{i,r,j}$ in \eqref{eq:clearing}
is important. It is applied to the polynomial specifying the initial
vector, before any current acts. No polynomial action on arbitrary
classes has yet been constructed.

\begin{example}
For $\lambda=(5,3,1)$ in dimension three the row lists are
\[
 Z_1=(u,u,v,v,w),\qquad Z_2=(v,v,w),\qquad Z_3=(w).
\]
Before these simultaneous substitutions, the test on rows one and
two uses three arbitrary area times and one pair time $u$.
The single lowering can hit only the pair. Thus for $s\ge0$ the
coefficient of $z^{-s-1}$ in \eqref{eq:clearing} for $i=r=1$ gives
\[
 f_1[s+1]v(h)=f_1[s]v(uh).
\]
Two lowerings may hit the same pair, so the corresponding polynomial
in \eqref{eq:monic} is $(z-u)^2$. At $i=3$ the single volume contributes
$z-w$ for every $r\ge1$. For $i>3$ the polynomial is $1$.
\end{example}

\section{The bound from fusion products}
\label{sec:fusion}

Set $\g=\sln_m$ and let $\Ualg$ be the enveloping algebra of
$\g[t]$, graded by total mode number. For a dominant integral weight
$\nu$ write $V(\nu)$ for the simple $\g$-module of that highest
weight. We use its polynomial $\GL_m$ realization with partition
specified by the context. In particular $V(\omega_i)=\bigwedge^i U$.

\subsection*{The representation-theoretic input}
Take a finite list $(i_\alpha,l_\alpha)$ with $1\le i_\alpha<m$
and $l_\alpha\ge1$. At distinct complex numbers $b_\alpha$ form
the evaluation tensor product of the $V(l_\alpha\omega_{i_\alpha})$.
Thus $Xt^s$ acts by $\sum_\alpha b_\alpha^s X^{(\alpha)}$, where the
superscript specifies the tensor factor. The tensor $\topv$ of highest
vectors is cyclic by interpolation at the $b_\alpha$. Filter this tensor
product by $\Ualg_{\le p}\topv$. The associated graded is the
\emph{fusion product}, with grading given by $p$.

\begin{theorem}[Naoi, type $A$ case]\label{thm:naoi}
The fusion product has a cyclic presentation on a generator $v_0$
of grade zero. It has constant Cartan weight
$\sum_\alpha l_\alpha\omega_{i_\alpha}$, and
\begin{equation}\label{eq:naoi}
 \begin{gathered}
  e_i[s]v_0=0\quad(s\ge0),\qquad h_i[s]v_0=0\quad(s>0),\\
  ([z^p]F_i(z)^r)v_0=0
   \quad\text{for }r\ge1,\quad
   p<-\sum_{\alpha:\,i_\alpha=i}\min(r,l_\alpha)
 \end{gathered}
\end{equation}
for each simple root $i$.
\end{theorem}

We specify the passage from \cite[Definition 2.7 and Theorem 3.3]{Naoi}
to this formulation. The module denoted $W_{i,l}$ there has highest
vector of weight $l\omega_i$, killed by the positive-root currents,
the Cartan currents of positive mode, $f_i[1]$, $f_i[0]^{l+1}$ and
$f_j[0]$ for $j\ne i$. Commuting $f_i[1]$ and the $f_j[0]$ for $j\ne i$
with positive Cartan modes shows that every simple lowering operator
of positive mode kills the generator.
In type $A$ each negative root is an interval of simple roots, with
each simple root occurring once. In an interval containing $i$, put
the positive mode on $f_i$ and form brackets with the other simple
negative constants. All the factors kill the generator. When the
interval avoids $i$, the same conclusion holds with the mode on any
one factor. Hence the ideal $\g\otimes t\C[t]$ kills the generator and
therefore the module. What remains is the finite highest-weight
presentation of $V(l\omega_i)$, evaluated at zero. Translation gives
the required evaluation module. The simple raising currents generate
all positive-root currents by brackets, and the definition of $F_i$
above agrees with the expansion in \cite{Naoi}. In particular the
inequality in \eqref{eq:naoi} is strict and includes the shift by $-r$
in the leading power of $F_i(z)^r$.

\subsection*{The second filtration}
Let $\Fus_\lambda$ denote the fusion product with $c_i$ copies of
$V(\ell_i\omega_i)$, using \eqref{eq:factors}. The weight of its
generator is the restriction of $\lambda$ to $\g$. Indeed,
$\lambda_i-\lambda_{i+1}=\ell_i c_i$ for $1\le i<m$, with zero
padding as above. The sum in the cutoff in \eqref{eq:naoi} has
$c_i$ equal terms $\min(r,\ell_i)$, hence is $L_i(r)$. Write
$\qbin c=\prod_{j=1}^c(1-q^j)$, with $\qbin 0=1$.
For a graded space $M$ with finite-dimensional homogeneous pieces
write $\Hilb M=\sum_w(\dim M[w])q^w$.

\begin{proposition}\label{prop:bound}
Coefficientwise in $q$,
\[
 \Hilb Q_\lambda\ \le\
 \frac{\Hilb \Fus_\lambda}{\prod_{i=1}^n\qbin{c_i}} .
\]
\end{proposition}
\begin{proof}
To recover Naoi's relations from \eqref{eq:clearing}, we need
to retain the leading term and discard the terms involving
$A_{i,r,j}$ for $j>0$. Since these coefficients raise the degree
in $R$, we use the decreasing filtration by color-current submodules
\begin{equation}\label{eq:B}
 B_k=\sum_{j\ge k}\Ualg\,v(R[j])\qquad (k\ge0).
\end{equation}
The scalar matrix currents commute with $\g[t]$. By
\eqref{eq:power} and \eqref{eq:lists}, the scalar current of
mode $s>0$ takes $v(h)$ to $v\bigl((\sum_i i\ell_i p_s(T_i))h\bigr)$,
since each block of height $i$ occurs in $i$ row lists. The
identity matrix in mode zero acts by $d$. Thus $B_0$ is stable
under $\gln_m[t]$ and contains $v(1)$, so Lemma~\ref{lem:cyclic}
gives $B_0=Q_\lambda$. Also $B_{w+1}[w]=0$ because all modes are
nonnegative.

For $h\in R[k]$, take the class of $v(h)$ modulo $B_{k+1}$.
The positive Cartan modes kill it by \eqref{eq:cartan}, and
\eqref{eq:raising} holds before taking this quotient. In
\eqref{eq:clearing} every term with $j>0$ has all its coefficients
in $B_{k+1}$. The monic term thus gives
\[
 ([z^p]F_i(z)^r)v(h)=0\pmod{B_{k+1}}\qquad
       (p<-L_i(r)).
\]
This supplies every relation in \eqref{eq:naoi} with the required
highest weight. By Theorem \ref{thm:naoi} there is a graded surjection
\begin{equation}\label{eq:surj}
 R[k]\otimes_{\C}\Fus_\lambda\ \longrightarrow\ B_k/B_{k+1},
 \qquad h\otimes v_0\longmapsto v(h)\bmod B_{k+1},
\end{equation}
where the first factor has weight $k$ and trivial $\g[t]$ action.
Sum in each weight and use $\Hilb R=\prod_i\qbin{c_i}^{-1}$.
\end{proof}

This bound uses all the diagonal multipliers, including ones of
arbitrarily high Taylor weight. It applies before any localization
in the parameters. In particular it bounds even classes that might
disappear upon separating times.

\section{Detection by Gram minors and volumes}
\label{sec:detection}

For each row $a$ of $X(t)$ write $r_a(t)=\sum_j X_{aj}(t)u_j\in U[[t]]$.
Define
\begin{align}
 M_i(u)&=\sum_{1\le a_1<\cdots<a_i\le n}
  (r_{a_1}(u)\wedge\cdots\wedge r_{a_i}(u))^{\otimes 2}
       &&(1\le i<n),\label{eq:minor}\\
 M_n(u)&=r_1(u)\wedge\cdots\wedge r_n(u).
       \label{eq:volume}
\end{align}
For $i<n$ the coordinate with two increasing color lists $I,J$ of
length $i$ is the minor $\det (X(u)^\top X(u))_{I,J}$ by Cauchy--Binet.
For $i=n$ the coordinates are the oriented volumes. Thus all
coefficients in \eqref{eq:minor}--\eqref{eq:volume} are polynomials in
\eqref{eq:measurements}. In fact $M_i$ takes values in $V(\ell_i\omega_i)$.
For $i=n$ this is just $\bigwedge^n U$. For $i<n$, every nonzero
decomposable $i$-wedge is in the $\GL_m$-orbit of
$u_1\wedge\cdots\wedge u_i$. The tensor squares of these wedges
therefore span the submodule generated by
$(u_1\wedge\cdots\wedge u_i)^{\otimes 2}$. By complete reducibility
and the one-dimensional top weight space, this is the highest-weight
summand $V(2\omega_i)$.

Using the parameters in \eqref{eq:ringR}, set
\[
 \W_\lambda=\bigotimes_{i=1}^n
                 V(\ell_i\omega_i)^{\otimes c_i}.
\]
Polarize the tensor-valued polynomial of total input degree $d$
\begin{equation}\label{eq:tensor}
  \bigotimes_{i=1}^n\ \bigotimes_{\alpha=1}^{c_i} M_i(T_{i,\alpha})
\end{equation}
by \eqref{eq:polar}. This gives a map
$\Psi_\lambda:Q\to \W_\lambda\otimes\C[\T]$. Indeed on inputs of a
fixed Taylor weight the output has that total parameter degree, and
the spatial current images are killed by invariance. The color current
$Xt^s$ intertwines with
\begin{equation}\label{eq:action}
  \sum_{i,\alpha} T_{i,\alpha}^s X^{(i,\alpha)}
\end{equation}
by equivariance of each block at its own time.

\begin{lemma}\label{lem:top}
The map $\Psi_\lambda$ vanishes on $Q_{>\lambda}$. On $Q_\lambda$
it satisfies
\[
 \Psi_\lambda(v(h))=\gamma_\lambda\, h(\T)\,\topv,
 \qquad \gamma_\lambda=\frac{\prod_a\lambda_a!}{d!},
\]
where $\topv$ has factor $(u_1\wedge\cdots\wedge u_i)^{\otimes\ell_i}$
at block $(i,\alpha)$.
\end{lemma}
\begin{proof}
A term of a block of height $i$ uses $\ell_i$ letters on each of
$i$ distinct rows. For any selection of $p$ rows, the total number
of letters from them is at most
\[
 \sum_i\ell_i c_i\min(i,p)=\sum_{a=1}^p\lambda_a .
\]
This excludes every strictly earlier sorted profile. For the ordered
profile $\lambda$ equality holds on every initial segment of rows.
Each block must attain its own bound on each such segment. Hence a
height-$i$ block uses exactly rows $1,\ldots,i$. Each row sees the
list \eqref{eq:lists}, so diagonal representatives contribute the
scalar $h(\T)$ with the same normalization as $v(1)$. To compute that
normalization set $r_a=s_a u_a$ with no higher modes. The coefficient
of $\prod_a s_a^{\lambda_a}$ in \eqref{eq:tensor} is $\topv$. Formula
\eqref{eq:polar} gives the stated factorial.
\end{proof}

\begin{theorem}\label{thm:layer}
The map induced by $\Psi_\lambda$ on $Q_\lambda$ is injective.
Its image equals the $R$-span of the current descendants of $\topv$
under \eqref{eq:action} and is free of rank $\dim \W_\lambda$ over $R$.
Every map \eqref{eq:surj} is an isomorphism. In particular
\begin{equation}\label{eq:hilb}
 \Hilb Q_\lambda
     =\frac{\Hilb\Fus_\lambda}{\prod_i\qbin{c_i}} .
\end{equation}
\end{theorem}
\begin{proof}
By Proposition~\ref{prop:bound} it suffices to find, in the image,
a linearly independent family with graded dimensions given by
the right side of \eqref{eq:hilb}. We first choose the current
operators that account for the numerator.

Fix one assignment of pairwise distinct complex numbers to the
parameters $\T$. Choose homogeneous $D_1,\ldots,D_N\in\Ualg$ of
mode weights $b_1,\ldots,b_N$ such that the symbols of $D_j\topv$
form a graded basis of the fusion product at those numbers.
The vectors themselves form a basis of the filtered tensor product
at this assignment. In particular $N=\dim\W_\lambda$.

Return to independent variables. The columns $D_j\topv$ now have
polynomial entries under \eqref{eq:action}. Their determinant is
nonzero by the preceding assignment, so they are independent over
the fraction field of $\C[\T]$. By Lemma \ref{lem:top}, for each
homogeneous basis element $h$ of $R$ we have
\begin{equation}\label{eq:independent}
 \Psi_\lambda(D_j v(h))
     =\gamma_\lambda h(\T)\,D_j\topv .
\end{equation}
The right sides, as $j$ and $h$ vary, are independent over $\C$.
They have weights $b_j+\deg h$. Since $\sum_j q^{b_j}=\Hilb\Fus_\lambda$,
their graded dimensions attain the entire upper bound of Proposition
\ref{prop:bound}. Thus the vectors $D_jv(h)$ form a basis of the layer
and the map on it is injective. The image has $R$-basis $D_j\topv$.
By cyclicity it contains every current descendant of $\topv$ and
is spanned over $R$ by these descendants. Finally \eqref{eq:surj}
is a surjection in each grade and for each $k$. Equality of the finite
sums of dimensions in every grade forces every such map to be an
isomorphism.
\end{proof}

\begin{proof}[Proof of Theorem \ref{thm:fft}]
Let a class in $Q$ be killed by all the maps $\Psi_\lambda$ for the
partitions of common parity. If nonzero, take the first step of the
increasing spatial filtration containing the class. Its image on this
layer is nonzero, and the layer has common parity. Lemma \ref{lem:top}
and Theorem \ref{thm:layer} show that the corresponding $\Psi_\lambda$
detects it, a contradiction.

In weight $w$ the direct sum of the maps $\Psi_\lambda$ is
therefore an injection of finite-dimensional spaces. Its dual is
surjective onto $Q[w]^*$, the invariant space of Lemma~\ref{lem:dual}.
The coordinate functionals on the target of the injection extract
coefficients of total parameter degree $w$ from \eqref{eq:tensor}.
They give products of Gram minor and volume coefficients. Expanding
the minors expresses each product in \eqref{eq:measurements}, with
the coefficient indices still summing to $w$.

Setting the extra inputs to zero as in Section~\ref{sec:filtration}
preserves this description for the original number of labels.
Degree zero consists of the constants.
\end{proof}

\begin{remark}
The distinct values chosen in Theorem \ref{thm:layer} witness a
nonzero determinant. The proof that there are no further classes
comes from the bound before making this choice. Similarly, the
$R$-module structure of the detected layer is a conclusion of
\eqref{eq:independent}. The use of the separate row lists in
Section \ref{sec:relations} did not rely on that conclusion.
\end{remark}

\section{Consequences and examples}
\label{sec:consequences}

\subsection{Characters and a mixed example}
Let $\ch_q$ record Taylor weights by $q$ and constant diagonal color
weights by $x_1,\ldots,x_m$. For a polynomial homogeneous of degree $d_j$
in the coefficients of column $j$ for each $j$, we record
$x_1^{d_1}\cdots x_m^{d_m}$. This convention records the weights
of the input space paired with the polynomials in \eqref{eq:polar}.
The isomorphisms \eqref{eq:surj} preserve these characters, with the
central weight in each module set by its total degree $d$.
Consequently in degree $d$ the character of the special orthogonal
invariant space is
\begin{equation}\label{eq:char}
 \sum_{\substack{c_1,\ldots,c_n\ge0\\
                  \sum_{i<n}2i c_i+n c_n=d}}
 \frac{\ch_q\Fus_\lambda}{\prod_{i=1}^n\qbin{c_i}},
 \qquad \lambda_a=\sum_{i\ge a}\ell_i c_i .
\end{equation}
Here $(q)_0=1$ and the empty fusion product is the trivial module.
For the full orthogonal group keep just the terms with $c_n$ even.
Indeed reflection in one coordinate multiplies every monomial of the
given row counts by $(-1)^{c_n}$. For fewer colors than
\eqref{eq:stable}, compute at any enlarged size and set the unused
color variables to zero. This retains exactly the input multidegrees
on the original labels.

\begin{example}\label{ex:mixed}
Take $n=3$ and $\lambda=(3,1,1)$. There is one Gram block and one
volume block. The underlying tensor product is
$\Sym^2 U\otimes\bigwedge^3 U$. By the exterior Pieri rule it has the
two summands of highest weights $(3,1,1)$ and $(2,1,1,1)$.
The first summand is generated under the mode-zero action by
$\topv=u_1^2\otimes(u_1\wedge u_2\wedge u_3)$. The other appears in
grade one. To check this, consider the equivariant map
\[
  ab\otimes \xi\ \longmapsto\
        a\otimes(b\wedge\xi)+b\otimes(a\wedge\xi)
    \quad\text{to } U\otimes\bigwedge^4 U.
\]
It kills $\topv$. It takes the result of applying $E_{41}[1]$ to
$\topv$ at the two evaluation points $s,t$ to
$2(t-s)u_1\otimes(u_1\wedge u_2\wedge u_3\wedge u_4)$, which is nonzero
for $s\ne t$. Writing $s_\mu$ for a Schur polynomial, this layer
therefore contributes
\[
 \frac{s_{(3,1,1)}+q\,s_{(2,1,1,1)}}{(1-q)^2}.
\]
The $q$ in the numerator records the extra mode needed to distinguish
the two tensor factors.
\end{example}

\subsection{The reduced arc ring}
Write $Y=\operatorname{Spec}(\C[V^m]^{\SO_n})$. The same coordinate
description of arcs makes sense for $Y$ by imposing all coefficients
of its polynomial equations.

\begin{corollary}\label{cor:reduced}
Pullback identifies $\C[\arc Y]_{\red}$ with
$P^{\SO_n(\C[[t]])}$. This ring is a unique factorization domain.
\end{corollary}

\begin{proof}
The classical first fundamental theorem and Theorem \ref{thm:fft}
give surjectivity. To identify the kernel with the nilradical,
it suffices to show that each element of the kernel vanishes on
every field-valued arc of $Y$. We will lift a translate of the
arc to a matrix of vectors and then specialize back to the
original arc.

For any field extension $K/\C$ consider a $K$-point of
$\arc Y$ with symmetric Gram series $B(t)$ and volume series $p_I(t)$
over $K$. In particular all $(n+1)$-minors of $B$ vanish and
\begin{equation}\label{eq:identities}
 p_I p_J=\det B_{I,J}.
\end{equation}
These identities hold on the classical quotient, so they hold as series.

Make the substitution $t\mapsto u+t$ into $K[[u,t]]$ and extend the
coefficient field for the $t$-series to an algebraic closure $L$ of
$K((u))$. The rank $r$ of $B(u+t)$ over $L((t))$ equals the rank of
its constant matrix $B(u)$, since a nonzero minor of the original
series stays nonzero at $u$. Thus $r\le n$. Over $L[[t]]$ this matrix
is congruent to $\operatorname{diag}(I_r,0)$. Indeed at each step a
nonzero constant symmetric form has a vector of unit norm after
rescaling by a square root of a unit. Split off this vector
orthogonally and repeat. The remaining block of rank zero vanishes
over the fraction field and hence over the ring. We obtain an
$n$-row matrix of series with the required Gram matrix. If $r<n$,
all volumes vanish by \eqref{eq:identities}. If $r=n$, some principal
$n$-minor is a unit, as is seen by choosing $n$ independent columns
of the constant frame. One reflection if necessary realizes its
specified volume. Equation \eqref{eq:identities} then forces all
the others.

Any polynomial in the kernel of pullback vanishes on this translated
arc. Its value already belongs to $K[[u]]$, so setting $u=0$ gives
zero on the original arc. Taking all field-valued points, in particular
the residue fields of all primes, proves that the kernel consists of
nilpotents. The converse holds since $P$ is reduced.

Finally factor any nonzero invariant in the polynomial ring on the
input coefficients through some finite order $k$ containing it.
The connected jet group permutes the finitely many irreducible
factors up to scalars and hence fixes each of their lines. Its
characters are trivial since its Lie algebra
$\son_n\otimes\C[t]/(t^{k+1})$ is perfect and we are in characteristic
zero. Here $n\ge3$ is used. Each factor is therefore invariant,
and remains irreducible upon adjoining higher coefficients.
Factorization in $P$ gives existence and uniqueness in the invariant
ring.
\end{proof}

\subsection{The full time diagonal}
Give each of $d$ ordered input slots its own time variable.
An inner product identifies the times of two slots, and a volume
identifies the times of $n$ slots. For $d>n$ every multilinear
product of these factors thus leaves at least two independent times.
Can a nonzero class of coinvariants nevertheless be supported
entirely where all $d$ times coincide?
Let $S=\C[z_1,\ldots,z_d]$ and define
\[
 M_d=\frac{V^{\otimes d}\otimes S}{
 \displaystyle\sum_{X\in\son_n,\ s\ge0}
 \im\!\left(\sum_{j=1}^d z_j^s X^{(j)}\right)} .
\]
The notation $X^{(j)}$ means that $X$ acts on spatial slot $j$.
Put $y_j=z_j-z_d$ for $j<d$, let $L_d=M_d/z_d M_d$, and set
$\mathfrak m=(y_1,\ldots,y_{d-1})$ and $h=\sum_{j<d}y_j$.

\begin{corollary}\label{cor:depth}
For $d>n$ multiplication by $h$ on $L_d$ is injective.
In particular $H^0_{\mathfrak m}(L_d)=0$.
\end{corollary}

\begin{proof}
An ordered input $t^{a_1}v_1,\ldots,t^{a_d}v_d$ is represented by
$(v_1\otimes\cdots\otimes v_d)\prod_j z_j^{a_j}$. Thus $M_d$ is the
part of $Q$ of multidegree one in each of $d$ colors. For every
partition $\pi$ into pairs and $n$-sets, contract by the corresponding
inner products and volumes and identify the times in each block.
This gives an $S$-linear map to a polynomial ring with one variable
per block. The coefficient functionals of these maps are
the multilinear products of Gram and volume coefficients evaluated
on ordered inputs. In \eqref{eq:polar} only the assignment of
each input to its own color contributes, so the corresponding
polarized functionals differ by the common factor $1/d!$.
By Theorem~\ref{thm:fft} these products span the multilinear
invariants in each weight. Hence the block maps are jointly
injective.

To see why injectivity survives setting $z_d=0$, change variables
to $y_1,\ldots,y_{d-1},z_d$ and put $y_d=0$. By the binomial
theorem the current relations with $z_j^s$ and those with $y_j^s$
generate the same submodule, since either set is obtained from
the other by translation. The latter relations involve only the
$y_j$, so $M_d=L_d\otimes_\C\C[z_d]$ in these coordinates.

For a partition $\pi$, write $u_B$ for the time of a block $B$
and $B_0$ for the block containing $d$. Set $v_B=u_B-u_{B_0}$.
The block map sends $z_d$ to $u_{B_0}$ and $y_j$ to $v_B$ for
$j\in B$. Thus the joint map is obtained from the centered map
by adjoining one free variable. Its restriction to the terms
independent of that variable is the desired injection on $L_d$.

In each centered target the image of $h$ is
$\sum_{B\ne B_0}|B|v_B$. Since $d>n$, every partition has at least
two blocks, so this is a nonzero linear form in independent
variables. Multiplication by it is injective in each target, hence
also on $L_d$. As $h\in\mathfrak m$, any class killed by
$\mathfrak m^k$ is killed by $h^k$ and must vanish.
\end{proof}

For example, when $n=3$ and $d=4$, the test for the layer
$(2,2,0)$ uses a single Gram minor. All four slots then have the
same time, so $h$ vanishes. The block maps on the whole module
allow a separate time for each pair. Expanding the minor shows
how to recover the original test by setting the two times equal.
It is before this specialization that multiplication by $h$ is
injective on the targets.

\subsection{Sums of pair insertions}
For an illustration of the last corollary, take a basis $A_\alpha$
of $\son_n$ and write $\eta=\sum_a e_a\otimes e_a$. Work in centered
coordinates with $y_d=0$. On the slots outside a pair $i,j$, let
$(b_\alpha)$ be any polynomial array satisfying the syzygy
\[
 \sum_\alpha\sum_{p\notin\{i,j\}} y_p A_\alpha^{(p)} b_\alpha=0
\]
in the free tensor space. With tensor factors put back in their
original order, form the class
\[
 \theta_{ij}(b)=
 \left[\sum_\alpha (A_\alpha^{(i)}\eta_{ij})\otimes b_\alpha\right]
 \ \in L_d .
\]
Apply the mode-one relation for $A_\alpha$ to
$\eta_{ij}\otimes b_\alpha$ and sum over $\alpha$. The displayed
syzygy cancels the terms on the other slots. Since
$A_\alpha^{(j)}\eta_{ij}=-A_\alpha^{(i)}\eta_{ij}$ by skew symmetry,
the remaining terms give $(y_i-y_j)\theta_{ij}(b)=0$.
Such classes can therefore
be supported on pair diagonals. Nevertheless for $d>n$ the
\emph{sum} of their images over all pairs contains no nonzero class
killed by a power of $\mathfrak m$. Indeed Corollary \ref{cor:depth}
applies to this sum as a submodule of $L_d$. The conclusion includes
all cancellations between different pairs.

The permutation action also has a description in centered
coordinates. A permutation $\sigma$ acts on tensor slots and sends
$y_j$ to $y_{\sigma(j)}-y_{\sigma(d)}$. The same translation
argument shows that this preserves the current relations, and it
preserves $\mathfrak m$ and the grading. In particular the socle
vanishes in every permutation type and Taylor weight of $L_d$ itself.

\section*{Use of artificial intelligence}
The author used OpenAI Codex to develop the proof and draft the
manuscript, ChatGPT to revise the exposition, and Google Gemini
to review the mathematical arguments.

\end{document}